\documentclass[article]{proc-bernd} 

\usepackage{amsmath, amsthm, amssymb, color}
\usepackage[colorlinks=true,linkcolor=blue,urlcolor=blue]{hyperref}
\usepackage{graphicx}
\usepackage{caption}
\usepackage{mathtools}
\usepackage{hyperref}
\usepackage{enumerate}
\usepackage{booktabs}
 \usepackage{comment}

\usepackage{cleveref}
\usepackage{verbatim}
\usepackage{tikz,tikz-cd,tikz-3dplot}
\usepackage{amssymb}
\usetikzlibrary{matrix}
\usetikzlibrary{arrows}
\usepackage{algorithm}
\usepackage[noend]{algpseudocode}
\usepackage{caption}
\usepackage[normalem]{ulem}
\usepackage{subcaption}
\usepackage{multicol}
\usepackage{makecell}
\usepackage{array}
\usepackage{enumitem}
\usepackage{adjustbox}
\newcommand{\fitmath}[2][0.9]{%
  \adjustbox{max width=#1\linewidth}{$\displaystyle #2$}}

\newtheorem{theorem}{Theorem}[section]

\newtheorem{proposition}[theorem]{Proposition}
\newtheorem{lemma}[theorem]{Lemma}
\newtheorem{corollary}[theorem]{Corollary}

\theoremstyle{definition}

\newtheorem{remark}[theorem]{Remark}

\newtheorem{example}[theorem]{Example}

\newcommand{\PP}{\mathbb{P}}
\newcommand{\A}{\mathbb{A}}

\newcommand{\QQ}{\mathbb{Q}}
\newcommand{\CC}{\mathbb{C}}
\newcommand{\ZZ}{\mathbb{Z}}

\newcommand{\KK}{\mathbb{K}}
\newcommand{\FF}{\mathbb{F}}

\usepackage{pict2e}
\makeatletter
\newcommand*{\fancy@bar}{\begin{picture}(0,0)
  \moveto(-.4,.14)\lineto(-.365,.14)\curveto(-.365,.055)(-.271,.026)(-.22,.026)%
  \lineto(.22,.026)\curveto(.271,.026)(.365,.055)(.365,.14)\lineto(.4,.14)%
  \lineto(.4,-.14)\lineto(.365,-.14)\curveto(.365,-.055)(.271,-.026)(.22,-.026)%
  \lineto(-.22,-.026)\curveto(-.271,-.026)(-.365,-.055)(-.365,-.14)\lineto(-.4,-.14)%
  \closepath\fillpath\end{picture}}
\newcommand*{\fancy@mbar}{\begin{picture}(0,0)
  \moveto(-.4,.012)\curveto(-.2,.03)(-.1,.07)(0,.07)\curveto(.1,.07)(.2,.03)(.4,.012)%
  \lineto(.4,-.012)\curveto(.2,-.03)(.1,-.07)(0,-.07)\curveto(-.1,-.07)(-.2,-.03)(-.4,-.012)%
  \closepath\fillpath\end{picture}}
\newcommand*{\fancy@sign}[2]{
  \begingroup\sbox\z@{$\m@th#1+$}\setlength\unitlength{\wd\z@}%
  \vphantom{+}\kern.5\wd\z@\vcenter{\hbox{#2}}\kern.5\wd\z@\endgroup}
\newcommand*{\fancyplus}{\mathbin{\mathpalette\fancy@sign{\fancy@bar\rotatebox{90}{\fancy@bar}}}}
\newcommand*{\fancyminus}{\mathbin{\mathpalette\fancy@sign{\fancy@mbar}}}
\makeatother

\title{Equations for the Universal Abelian Surface}

\author{Benjamin Hollering}
\address{MPI for Mathematics in the Sciences, Inselstr. 22, 04103 Leipzig, Germany}
\email{benjamin.hollering@mis.mpg.de}

\author{Felix Lotter}
\address{MPI for Mathematics in the Sciences, Inselstr. 22, 04103 Leipzig, Germany}
\email{felix.lotter@mis.mpg.de}

\author{Dmitrii Pavlov}
\address{MPI for Physics, Boltzmannstr. 8, 85748 Garching bei M\"unchen, Germany}
\email{pavlov@mpp.mpg.de}

\author{Bernd Sturmfels}
\address{MPI for Mathematics in the Sciences, Inselstr. 22, 04103 Leipzig, Germany}
\email{bernd@mis.mpg.de}


\date{}
\begin{document}

\begin{abstract} \noindent
A $(3,3)$-polarized abelian surface comes with an embedding into $\PP^8$. When the coordinates are adapted to the action of the Heisenberg group, the embedded surface is in Heisenberg normal form.
We resolve conjectures of Gruson-Sam and Ren-Sam-Sturmfels
by identifying $303$ minimal ideal generators 
for the universal~family of abelian surfaces in Heisenberg normal form. 
We give a self-contained introduction to these projective varieties and present an implementation 
of their group law in the computer algebra system Macaulay2.
\end{abstract}

\maketitle

\section{Introduction}
Students of number theory and algebraic geometry enjoy learning about the group law on plane cubic curves.
Later they study abelian varieties of dimension $g \geq 2$.
These are projective varieties which are also abelian groups.
Being both at the same time is not easy in practice.  The group is $(\CC^g,+)$
modulo a lattice $\ZZ^{2g}$. But how is this a projective variety?
How to write down homogeneous polynomials for this variety,
and how to express the group law geometrically?
General answers can be found in many sources, notably in the 1960s work
of David Mumford \cite{mumford}.

Classical geometry offers a beautiful hands-on recipe for $g=2$.
To specify~a general abelian surface with $(3,3)$-polarization, one has three degrees of freedom,
here encoded by a point $c = (c_0:c_1:c_2:c_3)$ in~$\PP^3$.
 A century ago, Arthur Coble~\cite{Coble1917, Coble1929} found the  following 
 homogeneous cubic polynomial
 in $9$ variables, that are the entries of a $3 \times 3$ matrix,
 and whose coefficients are  quartics in the parameters~$c$:
  \begin{equation}
 \label{eq:coblecubic} \begin{matrix} C & = &
 c_0 c_1 c_2 c_3  \cdot (x_{00}^3+x_{01}^3+x_{02}^3+x_{10}^3+x_{11}^3+x_{12}^3+x_{20}^3+x_{21}^3+x_{22}^3) \\
 & &  -\, \,c_0 (c_1^3+c_2^3+c_3^3)  \cdot (x_{00} x_{01} x_{02} +x_{10} x_{11} x_{12} +x_{20} x_{21} x_{22} ) \\
& & + \,\,c_1 (c_0^3+c_2^3-c_3^3)  \cdot (x_{00} x_{10} x_{20} +x_{01} x_{11} x_{21}+x_{02} x_{12} x_{22} ) \\
& & + \,\,c_2 (c_0^3-c_1^3+c_3^3)  \cdot (x_{00} x_{11} x_{22}+x_{01} x_{12} x_{20}+x_{02} x_{10} x_{21} ) \\
& & \,+\, \,c_3 (c_0^3+c_1^3-c_2^3) \cdot  (x_{00} x_{12} x_{21}+x_{01} x_{10} x_{22}+x_{02} x_{11} x_{20}).
\end{matrix}
\end{equation}
The hypersurface $\{C=0\}$ in $\PP^8$ is the {\em Coble cubic}.
Its singular locus is an abelian surface of degree $18$ in $\PP^8$.
Slicing this surface with a special subspace $\PP^4$, given in (\ref{eq:pee4}), 
yields a curve of degree $6$ and genus $2$.
Our surface is the Jacobian of that curve.
It is embedded in $\mathbb P^8$ in \emph{Heisenberg normal form} \cite{Gruson-Sam}.
The point $c$ is assumed to be generic, which means that it lies outside a certain union 
of $40$  planes in $\PP^3$. This is the reflection arrangement $\Delta$ of the group $G_{32}$. 
See \cite[\S 3.3]{Gruson-Sam} and \cite[\S 3]{Ren-Sam-Sturmfels}.

In \cite[Theorem 3.14]{Gruson-Sam}, Gruson and Sam showed that, by letting $c$ vary outside the  arrangement, one obtains a flat family of abelian surfaces $\mathcal X \subset (\PP^3 \setminus \Delta) \times \PP^8$ over $\PP^3 \setminus \Delta$. 
Inspired by \cite{kummerthreefold}, they remark
that the closure $\overline{\mathcal X}$ of $\mathcal X$ in $\PP^3 \times \PP^8$ is `like the universal (3,3) abelian surface'.
The variety $\overline{\mathcal X}$ was further examined by Ren, Sam and Sturmfels in \cite[\S 3]{Ren-Sam-Sturmfels}. Its projection into $\PP^8$ is the {\em Coble-Shioda variety} \cite[\S 5]{Gruson-Sam}. It is a birational model for the universal family over the moduli space of abelian surfaces with indecomposable $(3,3)$-polarization and level-$3$ structure. Both the universal abelian surface and its projection are five-dimensional projective varieties.

The two articles \cite{Gruson-Sam} and   \cite{Ren-Sam-Sturmfels}
ask for generators of the homogeneous prime ideals that define the two varieties  above.
Conjecture 3.5 in \cite{Ren-Sam-Sturmfels} suggests
$93$ polynomials for the universal abelian surface, and Conjecture 5.8 in \cite{Gruson-Sam} lists
$40$ polynomials for the Coble-Shioda variety. We here resolve both conjectures. 
Our Theorem~\ref{thm:main} states that $303$ ideal generators are needed for the
universal abelian surface. This disproves \cite[Conjecture 3.5]{Ren-Sam-Sturmfels}. Table \ref{tab:generators} lists the number of defining polynomials in each bidegree, and we analyse them in more detail in Section \ref{sec3}.
By eliminating the $c$-variables, we get the $40$ polynomials for the Coble-Shioda variety.
This proves \cite[Conjecture~5.8]{Gruson-Sam}. Theorem \ref{thm:main} thus complements the conceptual results of \cite{Gruson-Sam,weyman,rainssamANT}.

The present article is organized as follows.
In Section \ref{sec2} we introduce our primary object of interest, the universal abelian surface, and we state our main result,
describing the minimal generators of its prime ideal. Section \ref{sec3} contains a description of these generators and their structure. In Section \ref{sec4} we prove our main result and discuss strategies to show primality of polynomial ideals. Finally, Section \ref{sec5} is devoted to the group law on abelian surfaces. We review the description from \cite{benedetti2021geometry}, we present our \texttt{Macaulay2} implementation,
and we illustrate it with an example.

We close the introduction with a brief guide to the literature.
This will help our readers in
pursuing further studies on polynomial ideals for abelian varieties.

Computing equations of abelian varieties and their moduli is a classical problem in algebraic geometry, going back to the XIX and early XX century \cite{Coble1917, Coble1929, Riemann1857}. Modern treatments of this problem started with the work of Mumford \cite{mumford}. 
In this article we determine the equations of the universal abelian surface in $\mathbb{P}^3\times \mathbb{P}^8$.

 Related but much more studied are the equations of an individual principally polarized abelian surface embedded into $\mathbb{P}^8$. 
The homogeneous ideal of such a surface is generated by quadrics and cubics \cite[Theorem 6.13]{kempfbook}. 
In \cite{gunji} this ideal is given explicitly, with nine quadratic and three cubic generators.
The quadratics alone suffice to cut out the surface scheme-theoretically \cite{barth}, unless it is the product~of two elliptic curves. 
For recent work related to this question, see \cite{DecruKunzweiler}.
Note that \cite{kummerthreefold} offers a genus three level two analog of the genus two level three story in this paper.

\section{The Universal Abelian Surface}
\label{sec2}

We fix a field $\KK$ of characteristic $0$, and we consider the alternating trilinear form
\begin{align*}
 \Phi_c \,&=\, 
   c_0 (e_{123} + e_{456} + e_{789}) \,+\,  c_1 (e_{147} + e_{258} + e_{369}) \\
  &\hphantom{{}=\,{}} + c_2 (e_{159} + e_{267} + e_{348}) \,+\,  c_3 (e_{168} + e_{249} + e_{357})
\,\in\, \wedge_3 \KK^9 .
\end{align*}
Here $e_{ijk} = e_i \wedge e_j \wedge e_k$ are the $84$ standard basis vectors
of $\wedge_3 \KK^9$, and $c_0,c_1,c_2,c_3$ are unknowns that serve
as coordinates on $\PP^3$. We write the coordinates on $\KK^9$ as
$$ x\,\, =\,\, (x_{00},x_{01},x_{02},x_{10},x_{11},x_{12},x_{20},x_{21},x_{22}). $$
The indices are the $9$ points in the affine plane $\A^2(\FF_3)$ 
over the finite field $\FF_3$. This plane has $12$ lines,
each with $3$ points, pointing in $4$ directions.
The $12$ monomials in $\Phi_c$ are those lines.
For instance, the  coefficient of $c_3$ in $\Phi_c$ represents the three lines
in direction $(1,2)$.
 Namely, $e_{168}$ is the line $\{00,12,21\}$,
$e_{249}$ is the line $\{01,10,22\}$, and $e_{357}$ is the line $\{02,11,20\}$.
These triples are lines in the affine plane $\A^2(\FF_3)$.

We rewrite the trilinear form $\Phi_c$ as a skew-symmetric $9 \times 9$ matrix $M_c$:
\begin{equation} \label{eq:matrixM}
\fitmath{M_c\, = \,
\begin{bmatrix}
  0  & -c_0 x_{02} & c_0 x_{01} & -c_1 x_{20} & -c_2 x_{22} & -c_3 x_{21} & c_1 x_{10} & c_3 x_{12} & c_2 x_{11} \\
 c_0 x_{02} & 0 & -c_0 x_{00} & -c_3 x_{22} & -c_1 x_{21} & -c_2 x_{20} & c_2 x_{12} & c_1 x_{11} & c_3 x_{10} \\
 -c_0 x_{01} & c_0 x_{00} & 0 & -c_2 x_{21} & -c_3 x_{20} & -c_1 x_{22} & c_3 x_{11} & c_2 x_{10} & c_1 x_{12} \\
 c_1 x_{20} & c_3 x_{22} & c_2 x_{21} & 0 & -c_0 x_{12} & c_0 x_{11} & -c_1 x_{00} & -c_2 x_{02} & -c_3 x_{01} \\
 c_2 x_{22} & c_1 x_{21} & c_3 x_{20} & c_0 x_{12} & 0 & -c_0 x_{10} & -c_3 x_{02} & -c_1 x_{01} & -c_2 x_{00} \\
 c_3 x_{21} & c_2 x_{20} & c_1 x_{22} & -c_0 x_{11} & c_0 x_{10} & 0 & -c_2 x_{01} & -c_3 x_{00} & -c_1 x_{02} \\
 -c_1 x_{10} & -c_2 x_{12} & -c_3 x_{11} & c_1 x_{00} & c_3 x_{02} & c_2 x_{01} & 0 & -c_0 x_{22} & c_0 x_{21} \\
 -c_3 x_{12} & -c_1 x_{11} & -c_2 x_{10} & c_2 x_{02} & c_1 x_{01} & c_3 x_{00} & c_0 x_{22} & 0 & -c_0 x_{20} \\
 -c_2 x_{11} & -c_3 x_{10} & -c_1 x_{12} & c_3 x_{01} & c_2 x_{00} & c_1 x_{02} & -c_0 x_{21} & c_0 x_{20} & 0
\end{bmatrix}.
}
\end{equation}
For $x \in \KK^9$ fixed, the bilinear form $\Phi_c(x,\,\cdot\,,\,\cdot \,)$
is an element of $\wedge_2 \KK^9$. This is
the matrix $M_c$.
Its nine $8 \!\times\! 8$-sub-Pfaffians  are $x_{ij} \cdot C$, where
$C$ is the Coble cubic~(\ref{eq:coblecubic}).

For a general point $c \in \PP^3$, let $\mathcal{A}_c$ denote
the subvariety of $\PP^8$ defined by the $9$ quadratic equations
$\partial C / \partial x_{ij} = 0$. The matrix $M_c$ has rank $\leq 4$ precisely along $\mathcal A_c$. By \cite[Theorem 3.14]{Gruson-Sam}, $\mathcal{A}_c$ is a surface
of degree $18$; namely, it is an {\em abelian surface} with indecomposable $(3,3)$-polarization. The relevant discriminant for $c$ is an arrangement $\Delta$ of $40$ hyperplanes in $\PP^3$. We refer to \cite[Section 3.3]{Gruson-Sam} for details.

An abelian surface with indecomposable $(3,3)$-polarization is the Jacobian of a genus $2$ curve. The
{\em tricanonical embedding} of this curve can be recovered by intersecting
the surface $\mathcal{A}_c$ in $\PP^8$ with the 
linear space $\PP^4$ that is defined by
\begin{equation}
\label{eq:pee4}
\fitmath{
 {\rm rank}\,
\begin{bmatrix} 
x_{00} & \,\,x_{01}+x_{02} & \,\,x_{10}+x_{20} & \,\,x_{11}+x_{22} & \,\,x_{12} + x_{21} \\
\,3c_0 c_1 c_2 c_3 & -c_0 (c_1^3{+}c_2^3{+}c_3^3) &
 c_1 (c_0^3{+}c_2^3{-}c_3^3) & c_2 (c_0^3{-}c_1^3{+}c_3^3) & c_3 (c_0^3{+}c_1^3{-}c_2^3)\,
 \end{bmatrix} \,\leq \,1.
 }
\end{equation}

\begin{remark}
    A genus $2$ curve is usually given as a
double cover of $\PP^1$ ramified at six points. This familiar representation is
recovered in our setting as follows.
Consider the  projection to $\PP^3$ whose
center is seen in the first row of the matrix~\eqref{eq:pee4}:
\begin{equation}
\label{eq:center}
 \PP^8 \,\dashrightarrow \,\PP^3 \, , \,\,
x \,\mapsto \, (\,x_{01}-x_{02} \,:\,x_{10}-x_{20} \,:\,x_{11}-x_{22}  \,:\,x_{12} - x_{21} \,). 
\end{equation}
The image of the genus $2$ curve in $\PP^3$ is a {\em twisted cubic curve}, which is a $\PP^1$.
The map of curves is ramified at six points on the twisted cubic, 
corresponding to the \emph{Weierstra\ss{} points}.
By taking the Gale dual of the six points in $\PP^3$, we obtain 
 six points in $\PP^1$, and hence the familiar representation of the genus $2$ curve.
 This process is reversible: start from any six points in $\PP^1$, compute their Gale dual configuration,
 and  take the unique twisted cubic through those six points in~$\PP^3$.
\end{remark}

The abelian surface $\mathcal A_c$ sits in $\mathbb P^8$ in a special way.
Gruson and Sam  \cite{Gruson-Sam} call this the \emph{Heisenberg normal form}.
  We quickly recall the relevant background.
Let $A$ be a $(3,3)$-polarized abelian surface and  $\mathcal L$ a line bundle representing the $(3,3)$-polarization. The group $K(\mathcal L) := \{x \in A \ | \ t_x^* \mathcal L \cong \mathcal L \}$ is the 3-torsion of $A$, which is isomorphic to $\FF_3^4$. Here $t_x$ denotes translation by $x$ in the group law of $A$. The group $K(\mathcal L)$ acts on the points of $A$ by translation.
This action extends to $\mathbb P^8 \cong \mathbb P(H^0(A, \mathcal L)^{\vee}) \supseteq A$. The $\mathbb F_3$-vector space $K(\mathcal L)$ comes with a natural symplectic pairing \cite[p. 293]{mumford}. The coordinates on $\mathbb P(H^0(A, \mathcal L)^{\vee})$ can be chosen such that a fixed symplectic basis $\sigma_1, \sigma_2, \tau_1, \tau_2$ of $K(\mathcal L)$ acts on the projective coordinates as
\begin{equation}\label{eq:torsion-action}
\begin{aligned}
    \sigma_1 &: x_{i,j} \mapsto x_{i+1,j}, &\qquad \sigma_2 &: x_{i,j} \mapsto x_{i,j+1}, \\
    \tau_1 &: x_{i,j} \mapsto \omega^i x_{i,j}, &\qquad \tau_2 &: x_{i,j} \mapsto \omega^j x_{i,j},
\end{aligned}
\end{equation}
where $\omega$ is a fixed primitive cube root of unity \cite[Section 1.2]{Gruson-Sam}. The choice of the symplectic basis $\sigma_1, \sigma_2, \tau_1, \tau_2$ is called a \emph{level 3 structure} on the surface $A$. The projective representation of $K(\mathcal L) \cong \FF_3^4$ on $\mathbb P^8$ lifts to a linear representation of the \emph{Heisenberg group} $H_{3,2}$. For this reason, the resulting embedding of $A$ in $\mathbb P^8$ is referred to as the \emph{Heisenberg normal form} of $A$ with the specified level 3 structure.

The surfaces $\mathcal A_c$ are all embedded in this way. The transformations in \eqref{eq:torsion-action} map the surface $\mathcal A_c$ to itself. The level $3$ structure $\sigma_{c,1},\sigma_{c,2},\tau_{c,1},\tau_{c,2}$ of $\mathcal A_c$ is recovered by applying these coordinate changes to the identity element of $\mathcal A_c$. The point $c \in \mathbb P^3 \setminus \Delta$ also distinguishes this identity element \cite[Theorem 3.14]{Gruson-Sam}. It is given by
\[o_c \,\,:=\,\, \bigl(\,0:-c_0:c_0: -c_1 : -c_2 : -c_3 : c_1 : c_3 : c_2\, \bigr) \,\,\in \,\,
\mathcal{A}_c \,\,\subset\,\, \mathbb P^8.\]
This is one of the six Weierstra\ss{} points of the genus 2 curve cut out on $\mathcal A_c$ by \eqref{eq:pee4}.

Gruson and Sam \cite[Theorem 3.4]{Gruson-Sam} show that this data (a genus 2 curve with marked Weierstra\ss{} point and level 3 structure on its Jacobian) determines the point $c \in \mathbb P^3 \setminus \Delta$. By \cite[Theorem 3.14]{Gruson-Sam}, the curves with marked points and level structures form a family over $\mathbb P^3 \setminus \Delta$.
Hence $\mathbb P^3 \setminus \Delta$ is the moduli space of smooth genus 2 curves with a marked Weierstra\ss{} point and level 3 structure on the Jacobian.

\smallskip

We here study the homogeneous prime ideals for the varieties involved. The ideal $I(\mathcal A_c)$ is known from \cite{gunji}. Even though $\mathcal A_c$ is cut out by the $9$ quadrics $\partial C / \partial x_{ij}$ scheme-theoretically, these quadrics do not generate $I(\mathcal A_c)$. Three independent $6\times 6$-Pfaffians of $M_c$ are needed in addition to generate the ideal $I(\mathcal A_c)$. Note that all $6\times 6$-Pfaffians of $M_c$ are contained in $I(\mathcal A_c)$ since $M_c$ has rank $\leq 4$ along $\mathcal A_c$.

Letting $c$ vary, we obtain the universal abelian surface $\mathcal{A}$, our main object of study.
This is an irreducible variety of dimension~$5$ in $\PP^3 \times \PP^8$.
Namely, $\mathcal{A}$ is the closure of the set of all points $(c,x)$ where
$c \in \PP^3 \setminus \Delta$ and $x \in \mathcal{A}_c$. It compactifies the universal family of Jacobians for the moduli problem described above.
We write $I(\mathcal{A})$ for the bihomogeneous prime ideal of $\mathcal{A}$. This lives in the
$\ZZ^2$-graded polynomial ring $\QQ[c,x]$, which has $4+9=13$ variables $c_0,\ldots,c_3; x_{00},x_{01},\ldots,x_{22}$.

Let $\mathfrak{I}$ be the ideal generated by the partial derivatives
$\partial{C}/\partial{x_{ij}}$ of the Coble cubic~$C$ together with all $6 \times 6$ Pfaffians
of the $9 \times 9$-matrix $M_c$. These Pfaffians are $\QQ$-linearly independent,
so $\mathfrak{I}$ has $\binom{9}{6} = 84$ minimal generators
of degree $(3,3)$, in addition to the $9$ minimal generators of degree $(4,2)$.
The definition of $\mathcal{A}_c$ and our observation about the $8 \times 8$-Pfaffians
 imply that $\mathfrak{I}$ is contained in $I(\mathcal{A})$. But they are not equal,
which disproves \cite[Conjecture 3.5]{Ren-Sam-Sturmfels}.
Our main result describes~$I(\mathcal{A})$.

\begin{theorem} \label{thm:main}
The prime ideal of the universal abelian surface $\mathcal{A}$ is the quotient
$$ I(\mathcal{A}) \,\, = \,\, \,\mathfrak{I} : c_0 c_1 c_2 c_3 x_{00}\,. $$
This ideal is minimally generated by $303$ polynomials. Their bidegrees are in Table~\ref{tab:generators}.
\end{theorem}

\begin{table}[H]
\centering
\begin{tabular}{lccccccc}
\toprule
bidegree & $(4,2)$ & $(3,3)$ & $(0,6)$ & $(0,10)$ & $(2,6)$ & $(2,9)$ & $(2,10)$ \\
\midrule
generators & $9$ & $84$ & $4$ & $36$ & $80$ & $36$ & $54$ \\
\bottomrule
\end{tabular}
\caption{The $303$ minimal generators of $I(\mathcal{A})$ by bidegree.}
\label{tab:generators}
\end{table}

The projection of $\mathcal{A} \subset \PP^3 \times \PP^8 $ into the second factor 
 is the {\em Coble-Shioda variety}  $\mathcal{CS} \subset \PP^8$; see \cite[\S 5]{Gruson-Sam}.
Its prime ideal is the elimination ideal $\,I(\mathcal{CS}) = I(\mathcal{A}) \,\cap \,\QQ[x]$.
Theorem \ref{thm:main} implies  the following corollary,
which proves \cite[Conjecture~5.8]{Gruson-Sam}.

\begin{corollary} \label{cor:CS}
The Coble-Shioda variety $\mathcal{CS}$ has dimension $5$ and degree $105$ in~$\PP^8$.
Its ideal $I(\mathcal{CS})$ has $40$ minimal generators, namely  those of degrees
$(0,\star)$ in Table~\ref{tab:generators}.
\end{corollary}

All polynomials in Table~\ref{tab:generators} will be
discussed in detail in Section~\ref{sec3}. Direct computation in {\tt Macaulay2}
shows that the {\em multidegree} of the ideal in Theorem \ref{thm:main} is
\begin{equation}\label{eq:mdeg}
    \mathrm{mdeg}\bigl( I(\mathcal{A}) \bigr) \,\,=\,\, 630\,T_0^3T_1^3 \,+\, 450\,T_0^2T_1^4 \,+\, 144\,T_0T_1^5 \,+\, 18\,T_1^6.
\end{equation}
In geometric language, $[\mathcal{A}]$ is the class of the
universal abelian surface in the cohomology $H^*(\PP^3 \times \PP^8, \ZZ)$.
Here $T_0$ and $T_1$ are the hyperplane classes of $\PP^3$ and $\PP^8$. 
The trailing coefficient confirms that each abelian surface $\mathcal{A}_c$ has degree $18$ in $\PP^8$.
The leading coefficient $630 = 6 \times 105 = 6 \times {\rm deg}(\mathcal{CS})$ has the following meaning:

\begin{corollary} 
The map from $\mathcal{A}$ to $\mathcal{CS}$ is six-to-one. A general point $x \in \mathcal{CS}$ lies on a unique 
abelian surface 
$\mathcal A_c \subseteq \mathbb P^8$. Given the surface, there are six choices for $c$.
\end{corollary}
\begin{proof}
    The degree of the map comes from the preceding discussion. 
    For a general point $x \in \mathcal{CS}$, we have six choices of $c$ such that $x \in \mathcal A_c$. On the other hand,
    by \cite[Theorem 3.4]{Gruson-Sam}, for a general $c$ there are at least six distinct $c'$ with $\mathcal A_c = \mathcal A_{c'}$. They correspond to the Weierstra\ss{} points of the genus $2$ curve whose Jacobian is $\mathcal A_c$. 
\end{proof}

In light of our  discussion, we conclude that $\mathcal{CS}$ is a birational model for the~universal family over the moduli space of abelian surfaces with indecomposable $(3,3)$-polarization and level-$3$ structure: 
mapping $\mathcal A$ to $\mathbb P^8$ forgets the Weierstra\ss{} point.

\section{The Joy of Polynomials}
\label{sec3}

In this section, we study the (bi)homogeneous polynomials generating the vanishing ideals of the universal abelian surface $\mathcal A$ and the Coble-Shioda variety $\mathcal{CS}$.
A natural point of departure are the nine generators of bidegree $(4,2)$  in \Cref{tab:generators}. They are the minimal generators of the
Jacobian ideal of the Coble cubic $C$:
$$ {\rm Jac}_x(C) \,\, = \,\, \bigl\langle\, \partial{C} / \partial x_{ij} \,: \,  i,j \in \{0,1,2\} \,\bigr\rangle \quad 
\subset \,\,\, \QQ[c,x]. $$
The 84 generators of bidegree $(3,3)$ are the $6 \times 6$ Pfaffians of $M_c$. Recall that for generic $c$, $M_c$ has rank $4$ precisely along $\mathcal A_c$.
Together, they generate the ideal $\mathfrak{I}$ from above, and the restriction of $\mathfrak{I}$ to the complement of the hyperplane arrangement $\Delta$ cuts out the flat family $\mathcal X \subseteq (\mathbb P^3 \setminus \Delta)\times \mathbb P^8$ of abelian surfaces \cite[Theorem 3.14]{Gruson-Sam}. However, they do not cut out its closure $\mathcal A$ in $\mathbb P^8 \times \mathbb P^3$,
 as we will now see.

For this, we first derive the $40$ polynomials 
in Corollary \ref{cor:CS}
for the Coble-Shioda variety $\mathcal{CS}$.
Recall from (\ref{eq:coblecubic})
that $C$ is a $\QQ[c]$-linear combination of
five cubics in $\QQ[x]$. These span 
 the space of cubics in $\QQ[x]$
that are invariant under the Heisenberg group $H_{3,2}$.
As in \cite[\S 5.2]{Gruson-Sam}, consider the $5 \times 9$ Jacobian matrix of these five cubics:
$$ \fitmath{ {\rm CS}(x) \,=\,
\begin{bmatrix} 
x_{00}^2 & x_{01}^2 & x_{02}^2 & x_{10}^2 & x_{11}^2 & x_{12}^2 & x_{20}^2 & x_{21}^2 & x_{22}^2 \\
x_{01} x_{02} & x_{00} x_{02} & x_{00} x_{01} & x_{11} x_{12} & x_{10} x_{12} & x_{10} x_{11} & x_{21} x_{22} & x_{20} x_{22} & x_{20} x_{21} \\
 x_{10} x_{20} & x_{11} x_{21} & x_{12} x_{22} & x_{00} x_{20} & x_{01} x_{21} & x_{02} x_{22} & x_{00} x_{10} & x_{01} x_{11} & x_{02} x_{12} \\
 x_{11} x_{22} & x_{12} x_{20} & x_{10} x_{21} & x_{02} x_{21} & x_{00} x_{22} & x_{01} x_{20} & x_{01} x_{12} & x_{02} x_{10} & x_{00} x_{11} \\
 x_{12} x_{21} & x_{10} x_{22} & x_{11} x_{20} & x_{01} x_{22} & x_{02} x_{20} & x_{00} x_{21} & x_{02} x_{11} & x_{00} x_{12} & x_{01} x_{10}
 \end{bmatrix}. }
$$
This matrix has $126 = \binom{9}{4}$ maximal minors, of  degree $(0,10)$ and linearly independent.
They lie in $I(\mathcal{A})$ because the nine generators of ${\rm Jac}_x(C)$ are the entries~of
\begin{equation}
\label{eq:nine}
\fitmath{\ \ \bigl(\,
 3c_0 c_1 c_2 c_3\, ,\,
   - c_0 (c_1^3+c_2^3+c_3^3) ,\,
   c_1 (c_0^3+c_2^3-c_3^3),\,
   c_2 (c_0^3-c_1^3+c_3^3) ,\,
   c_3 (c_0^3+c_1^3-c_2^3)  \bigr)
\cdot {\rm CS}(x).
}
\end{equation}
Hence the rows of ${\rm CS}(x)$ are linearly dependent on $\mathcal{A}$
and on $\mathcal{CS}$. The $126$ maximal minors do not generate a prime ideal in $\QQ[x]$. 
To see this, we consider four $3 \times 9$ matrices $D_{ij}$, one for each of the
four directions $(i,j)$ in  $\A^2(\FF_3)$. Each matrix has
three non-zero entries $x_{ij}$ per row. The rows are the lines in that direction, e.g.
$$ D_{11} \,\, = \,\,
\begin{bmatrix}
 x_{00} & 0 & 0 &  0 & x_{11} & 0 &  0 & 0 &  x_{22} \\
 0 & x_{01} & 0 &  0 & 0 & x_{12} &  x_{20} & 0 & 0 \\
 0 & 0 & x_{02} &  x_{10} & 0 & 0 &  0 & x_{21} & 0 
\end{bmatrix}.
$$
The $5 \times 3$ matrix $\mathrm{CS}(x) D_{ij}^T$ has three rows
whose entries are identical polynomials in $x$.
Dividing them by their common entry, we obtain a $5 \times 3$ matrix
with three  rows $(1,\,1,\,1)$.
Deleting duplicate rows, we obtain a $3 \times 3$ matrix
whose determinant has degree $(0,6)$.
This polynomial vanishes on $\mathcal{CS}$ because
a monomial multiple of it vanishes on $\mathcal{CS}$.
We have thus identified the four  generators of degree $(0,6)$. 

\begin{example}
The generator of degree $(0,6)$  from the direction $(1,1)$ equals
\begin{equation}
\label{eq:3by3} {\rm det} \,
 \begin{bmatrix}
x_{00}^3+x_{11}^3+x_{22}^3 & x_{01}^3+x_{12}^3+x_{20}^3 & x_{02}^3+x_{10}^3+x_{21}^3 \\
      x_{00} \,x_{11}\, x_{22} & x_{01} \,x_{12} \,x_{20} & x_{02} \,x_{10} \,x_{21} \\
      1 & 1 & 1 
      \end{bmatrix}.
\end{equation}
This is obtained from $\mathrm{CS}(x) \cdot D_{11}^T$ by dividing
the first and fourth row by $3$, and by replacing the
three other rows, which are all multiples of $(1,1,1)$, with $(1,1,1)$.
\end{example}

The polynomials that cut out $\mathcal{CS}$ also vanish on $\mathcal A$. In particular, it follows from the grading that $\mathcal J \subsetneq I(\mathcal A)$. We have now explained the first four entries in Table~\ref{tab:generators}.

Before coming to the others, let us first discuss the
symmetries exhibited by our ideals and varieties.
Apparent from our definitions is
the group of affine transformations of the plane $\A^2(\FF_3)$
over the field $\FF_3$. This is a group of order $432 = 9 \cdot 48$:
$$ \mathrm{AGL}_2(\FF_3) \,=\, \FF_3^2 \rtimes \mathrm{GL}_2(\FF_3). $$
To describe its action explicitly, we identify $c_0, c_1, c_2, c_3$ with the directions in $\FF_3^2$:
\[
c_0 \rightarrow c_{01}\,,\,\, c_1 \rightarrow c_{10}\,,\,\, 
c_2 \rightarrow c_{11}\,,\,\, c_3 \rightarrow c_{12}.
\]
Thus all the variables in $\QQ[c,x]$ are indexed by vectors $v \in  \FF_3^2$.
We set $c_{-v} = -c_v$.

An element $(t, A)$ in the group $ \mathrm{AGL}_2(\FF_3)$  acts on 
the $9+4$ variables as follows:
\[
(t, A) \cdot x_v = x_{Av + t}, ~~ (t, A) \cdot c_v = c_{Av} \quad \mathrm{ for }~~ v \in \FF_3^2.
\]
Hence $\mathrm{AGL}_2(\FF_3)$ acts as a signed permutation group. 
The Coble cubic $C$ is invariant under this action, and so are our
ideals $\mathfrak{I}, {\rm Jac}_x(C)$ and $I(\mathcal{A})$.
To see this for~$\mathfrak{I}$, we
 label rows and columns of the matrix $M_c$ with  $\FF_3^2$ in lexicographic order.
 The $(v, w)$ entry of $M_c$ equals $c_{v-w} x_{-v-w}$, and the action of $(t, A)$
    on the  sub-Pfaffians gives that
   $\mathrm{Pf}(M_{K}) = \mathrm{Pf}(M_{AK +t})$ where $AK + t = \{Av + t ~:~ v \in K\}$. Thus 
   $\mathfrak{I}$ is invariant under the action of $\mathrm{AGL}_2(\FF_3)$ and since $\langle c_0 c_1c_2c_3 \rangle = \langle c_{10}c_{01}c_{11}c_{12} \rangle $ and $\langle x_{00} x_{01} \cdots x_{22}\rangle$ are  preserved, it follows that
   $I(\mathcal{A})$ is also invariant under $ \mathrm{AGL}_2(\FF_3)$.
   
The group $\mathrm{AGL}_2(\FF_3)$ acts on the  space $\QQ[c,x]_{(a,b)}$
of polynomials of degree $(a,b)$, and on the subspace $I(\mathcal{A})_{(a,b)}$
of polynomials that vanish on the universal abelian surface $\mathcal{A}$.
We now discuss representatives for the orbits of generators in Table \ref{tab:generators}.

\medskip

\noindent ${\rm degree}(4,2)$: Each partial derivative $\partial{C} / \partial x_{ij}$
is a representative under $\mathrm{AGL}_2(\FF_3)$. The action is transitive on the
nine entries of (\ref{eq:nine}), which generate  ${\rm Jac}_x(C)$.

\medskip

\noindent ${\rm degree}(3,3)$: These are the $6 \times 6$ sub-Pfaffians of $M_c$.
The orbit of a single pfaffian does not span the vector space $I(\mathcal{A})_{(3,3)} \simeq \QQ^{84}$.
But we can use the sum of $\mathrm{Pf}(M_{\{10,11,12,20,21,22\}})$ and $\mathrm{Pf}(M_{\{02,11,12,20,21,22\}})$.
If we apply $\mathrm{AGL}_2(\FF_3)$ to that sum of two Pfaffians,
then we get a spanning set for $I(\mathcal{A})_{(3,3)}$.

\medskip

\noindent ${\rm degree}(0,10)$: The $36$ generators are maximal minors of the 
matrix ${\rm CS}(x)$. The group $\mathrm{AGL}_2(\FF_3)$ acts on these $36$.
 They cut out the Coble-Shioda variety as a set \cite[Theorem 5.5]{Gruson-Sam}.
The orbit of the leftmost $5 \times 5$ minor of ${\rm CS}(x)$ spans $I(\mathcal{A})_{(0,10)}$.
\medskip

\noindent ${\rm degree}(0,6)$: The orbit of the generator (\ref{eq:3by3})
spans the $4$-dimensional space $I(\mathcal{A})_{(0,6)}$.

\medskip

We conclude this section with a uniform description of the ideal generators in degrees $(4,2)$, $(2,6)$, and $(0,10)$. 
Note that the coefficients of the Coble cubic \eqref{eq:coblecubic} are (up to scalars) the $4\times 4$ sub-Pfaffians of the following $5\times 5$ matrix:
$$\Lambda(c)\, := \, \begin{bmatrix}
    0&-c_0^2&-c_1^2&-c_2^2&-c_3^2\\
    c_0^2&0&-c_2c_3&-c_1c_3&-c_1c_2\\
    c_1^2&c_2c_3&0&c_0c_3&-c_0c_2\\ 
    c_2^2&c_1c_3&-c_0c_3&0&c_0c_1\\ 
    c_3^2&c_1c_2&c_0c_2&-c_0c_1&0
\end{bmatrix}.$$
Now, for $A\subseteq [9]$, we denote by $\mathrm{CS}_A$ the $5\times |A|$ submatrix of $\mathrm{CS}(x)$
that is obtained by picking the columns indexed by $A$.
We consider the following matrix:
$$
\begin{bmatrix}
    \Lambda(c) & -\mathrm{CS}_A\\
    \mathrm{CS}_A^T & 0 
\end{bmatrix}.
$$
The Pfaffian of this skew-symmetric matrix lies in $I(\mathcal{A})$ for all choices of $A$ with $|A|=1,3,5$. For $|A|=1$ we get the nine partial derivatives of degree $(4,2)$. When $|A|=3$, we get a spanning set for generators in degree $(2,6)$. Finally, when $|A|=5$, we recover the maximal minors of $\mathrm{CS}(x)$, i.e. the generators of degree $(0,10)$. 

We presently do not know a similarly natural description for the $36+54$ ideal generators in degrees $(2,9)$ and $(2,10)$. 
In degree $(2,10)$, the $\mathrm{AGL}_2(\mathbb{F}_3)$-orbit of a single polynomial still spans the linear space spanned by the minimal generators of this degree. 
However, we were unable to find such a polynomial for degree $(2,9)$: here three polynomials suffice. Since the polynomials of these two degrees have many terms, we refrain from listing them here directly. They are available at \cite{zenodo}. 

\section{Proof of Primality}
\label{sec4}

We here establish our main result.
Let $P$ be the ideal generated by the $303$ polynomials in
Table \ref{tab:generators}. We described these in Section \ref{sec3}.
We now show that $P$ cuts out the universal abelian surface set-theoretically, i.e.\ $\mathcal{A} = \mathcal{V}(P)$, and that it is in fact a prime ideal. Our proof is based on the following simple standard lemma. 

\begin{lemma}
\label{lemma:primality}
Let $J \subset \mathbb{K}[z_1, \ldots, z_n]$ be an unmixed ideal where $\mathcal{V}(J)$ is irreducible and either $\mathrm{mdeg}(J) 
\!=\! \mathrm{mdeg}(\sqrt{J})$ or $J$ is generically reduced. Then $J$ is~prime. 
\end{lemma}

We now use this lemma to complete the proof of Theorem \ref{thm:main}. Our task is to
 show that $P$ is unmixed, $\mathcal{V}(P)$ is irreducible, and $\mathrm{mdeg}(P) = \mathrm{mdeg}(\sqrt{P})$. After the proof, we provide additional commentary on how this strategy might be adapted to other applications in nonlinear algebra. Some parts of the proof are computational, and the code for performing these computations is available at \cite{zenodo}. 

\begin{proof}[Proof of Theorem \ref{thm:main}]
We claim that the variety $\mathcal{V}(P)$ is irreducible and equals $\mathcal A$ set-theoretically.
For this we use the results in the proof of \cite[Proposition 5.3]{Gruson-Sam}. In that proof, it is shown for $\mathbb P^3 \ \setminus \mathcal V(c_0c_1c_2c_3) \subseteq U \subseteq \mathbb P^3$ (cf.\ the description of `family 6' at the beginning of \cite[Section 4]{Gruson-Sam}) that the following subvariety is irreducible:
\[Z \,\,:=\, \bigl\{(c,x) \in U \times \mathbb P^8 \ | \ \mathrm{rank} \  M_c(x) < 6 \bigr\} .\]
Here $M_c = M_c(x)$ is the matrix in \eqref{eq:matrixM}.
We may assume $U = \mathbb P^3 \ \setminus \mathcal V(c_0c_1c_2c_3)$. Since $Z$ is irreducible, the closure of $Z$ in $\mathbb P^3 \times \mathbb P^8$ is $\mathcal A$. On the other hand, since $\mathfrak I$ contains the $6\times 6$-Pfaffians of $M_c(x)$ and is contained in $I(\mathcal A)$, we have 
\[\mathcal V(\mathfrak I) \cap (U \times \mathbb P^8) \,=\, Z.\] 
This implies that the closure of $Z$ in $\mathbb P^3 \times \mathbb P^8$ is $\mathcal V( \mathfrak I : (c_0 c_1 c_2 c_3)^\infty)$. A computation shows that $\mathfrak I : (c_0 c_1 c_2 c_3)^\infty = \mathfrak I : (c_0 c_1 c_2 c_3)$. Since $Z$ is irreducible, so is its closure and thus we have $\mathcal A = \mathcal V(\mathfrak I : c_0 c_1 c_2 c_3) = \mathcal V(\mathfrak I : c_0 c_1 c_2 c_3 x_{00}) = \mathcal V(P)$. By Hilbert's Nullstellensatz, we conclude that $\sqrt{P} = I(\mathcal{A})$. This establishes the claim.

We next show that $P$ is unmixed. Let
$M'$ be the skew-symmetric $8 \times 8$ matrix 
that is obtained from $M_c(x)$ by deleting the first row and column. 
Let $I'$ be the ideal of $6\times 6$ sub-Pfaffians of $M'$ and $I$ the ideal of such sub-Pfaffians of $M_c(x)$, and set $h:=c_0c_1c_2c_3x_{00}$.
Computations with {\tt Macaulay2} show~that 
\begin{equation}
\label{eq:colons} I:x_{00}^\infty \,\,=\,\, I':x_{00}^\infty \quad {\rm and} \quad P \,\,=\,\, I:h^\infty. 
\end{equation}
Consider the localization $R_h$ of the polynomial ring $R= \QQ[c,x]$ at $h$. 
The identities in (\ref{eq:colons}) show that the three ideals agree after localization. Hence
 $PR_h = IR_h = I'R_h$.

For any quadruple $A\subset [8]$, let $M_{A,A}$ be
the principal $4\times 4$ submatrix of $M'$ whose rows and columns are indexed by $A$.
Pick an index set $A$ such that $\mathrm{Pf}(M_{A,A}) \neq 0$ as an element of $R$. 
Up to a simultaneous permutation of rows and columns, we~have 
$$M' = \begin{bmatrix}
    M_{A,A} & M_{A,B}\\
    -M_{A,B}^T & M_{B,B}
\end{bmatrix},$$
where $B= A^c$. Now, since $M'$ is skew-symmetric,  it admits transformations
$$
Q^T M' Q \,=\, \begin{bmatrix}
    M_{A,A} & 0\\
    0 & \Sigma
\end{bmatrix} \quad {\rm where} \quad Q \,=\, 
\begin{bmatrix}
    I & -M_{A, A}^{-1}M_{A, B} \\
    0 & I
\end{bmatrix},
$$
We note that $Q$ is invertible, and its entries are  in the localization $R_{\mathrm{Pf}(M_{A,A})}$.
The skew-symmetric matrix $\Sigma$ is the Schur complement of $M'$ with respect to $M_{A,A}$. 

We next observe that $\mathrm{Pf}_6(Q^TM'Q)=\mathrm{Pf}_6(M')$, where $\mathrm{Pf}_6$ 
denotes the ideal in $R_{\mathrm{Pf}(M_{A,A})}$ generated by the
$6\times 6$ sub-Pfaffians of the corresponding matrices. Here $m_{ij}$ and $\sigma_{ij}$ are the entries of $M_{A,A}$ and $\Sigma$, respectively. 
Furthermore, 
\[\mathrm{Pf}_6(M'\,)\,=\langle \mathrm{Pf}(M_{A,A})\sigma_{ij},\mathrm{Pf}(\Sigma)m_{ij}\rangle,\] 
which can again be shown by direct computation. 
This implies 
\[\mathrm{Pf}_6(M')R_{\mathrm{Pf}(M_{A,A})} = \langle \sigma_{ij} \rangle R_{\mathrm{Pf}(M_{A,A})}.\]
Indeed, localizing at $\mathrm{Pf}(M_{A,A})$ leaves us with $\sigma_{ij}$, and the elements of $\langle \mathrm{Pf}(\Sigma)m_{ij}\rangle$ are already in $\langle \sigma_{ij}\rangle$. Now let $S:=R_{h\mathrm{Pf}(M_{A,A})}$. Then $PS=I'S=\langle \sigma_{ij}\rangle S$. So $PS$ is cut out by $6$ equations and has codimension $6$. It is thus a complete intersection in $R_{h\mathrm{Pf}(M_{A,A})}$ and is therefore unmixed. 
Direct computation shows that $P:\mathrm{Pf}(M_{A,A})^\infty=P$ for $A = \{1,5,7,8\}$.
Therefore, the natural map $P\to PS$ is height-preserving. Since $PS$ is unmixed, this implies that $P$ is also unmixed.

Thus since $\mathcal{V}(P)$ is irreducible and $P$ is unmixed, we have that $P$ is a primary ideal of some length $\lambda$ over $\sqrt{P}$. This implies that $\mathrm{mdeg}(P)=\lambda \,\mathrm{mdeg}(\sqrt{P})$, where $\mathrm{mdeg}$ denotes the multidegree \cite[Section 8.5]{combinatorial-commutative-algebra}. To prove the theorem, it remains to show that $\lambda=1$. The coefficient at $T_1^6$ in $\mathrm{mdeg}(\sqrt{P})$ is equal to $18$. This is the degree of an individual abelian surface in $\mathbb{P}^8$. A direct computation shows that the corresponding coefficient in $\mathrm{mdeg}(P)$ is also $18$, implying $\lambda=1$; see \eqref{eq:mdeg}.
\end{proof}

Our result addresses a conundrum that is familiar in nonlinear algebra. One is given a set of
polynomials $F = \{f_1, \ldots, f_m\}$ and wishes to show that $J = \langle F\rangle$ is prime.
But, a direct check, such as $\texttt{isPrime J}$ in \texttt{Macaulay2}, does not finish. The proof strategy we employed here lets us sidestep this difficult computation. As our proof shows, it is often easier 
 both theoretically and computationally. For example, the irreducibility of $\mathcal{V}(J)$ may be checked with  \emph{numerical irreducible decomposition} as implemented in \texttt{HomotopyContinuation.jl} \cite{HomotopyContinuation.jl} which is usually much faster than a symbolic primary decomposition. While our argument for unmixedness is specific to determinantal ideals, in general it can be checked  in several ways. For instance, if $J$ has an initial ideal which is unmixed then $J$ is unmixed. Alternatively, by \cite{EHV92},
  $J$ is unmixed if and only if $\mathrm{codim}\ \mathrm{Ext}^d_R(R/J, R) > d$ for  $d > \mathrm{codim}\ J$. We attempted this computation for our ideal $\mathfrak{I}:c_0c_1c_2c_3x_{00}$ and it did not finish. However, it did succeed for the conjectured ideal of 40 polynomials which generate the Coble-Shioda ideal, while a direct primality check still failed. Lastly, checking that $J$ is generically reduced only requires computing the rank of the Jacobian of $J$ at a single point, which is typically easy. Computing the multidegree also requires only a single Gr\"obner basis of $J$ with respect to any term order and the multidegree of $\sqrt{J}$ can be found with numerical nonlinear algebra methods such as 
  monodromy~\cite{HomotopyContinuation.jl}. 

\section{Computing the Group Law}
\label{sec5}

We now describe the group law on the abelian surface $\mathcal{A}_c$.
Here $c$ is a point in $\PP^3 \setminus \Delta$,
where $\Delta$ is the arrangement of $40$ planes in \cite[Section 3.3]{Gruson-Sam},
so that $\mathcal{A}_c$ is smooth  and irreducible.
What follows is an exposition of \cite[Section 6]{benedetti2021geometry}. Our contribution
 is the implementation of this group law in \texttt{Macaulay2}, available at~\cite{zenodo}. 
 
Recall that  the abelian surface $\mathcal{A}_c$ consists of all points $x$ such that the
matrix $M(x) = \Phi_c(x, \,\cdot\,,\,\cdot\,)$ has rank at most $4$. In fact, for any such point $x$, the rank 
of $M(x)$ is exactly $4$.
The identity element in the group structure on $\mathcal A_c$ is the point
$$ o_c \,\,:=\,\, \bigl(\,0:-c_0:c_0: -c_1 : -c_2 : -c_3 : c_1 : c_3 : c_2\, \bigr) \,\,\in \,\,
\mathcal{A}_c \,\,\subset\,\, \mathbb P^8. $$
For  $p \in \mathcal A_c$, the 
skew-symmetric $9 \times 9$-matrix  $M(p) = \Phi_c(p,\,\cdot\,\,\cdot\,)$ has
rank $4$. Its~kernel defines a linear subspace $\PP^4$ in $\PP^8$.
We intersect the surface with that subspace:
$$ C_p \,\,:= \,\,\mathcal A_c \,\cap \, \mathbb P(\ker M(p)) .$$ 
This is a smooth curve of genus $2$ and degree $6$ in $\PP(\ker M(p)) \simeq \PP^4$.
In fact, by \cite[Theorem 3.6]{Gruson-Sam}, the intersection of $\mathcal{A}_c$ with
 any subspace $\mathbb P^4$ that lies in the Coble cubic is a smooth genus $2$ curve.
 Conversely, for every genus $2$ curve $C$ contained in $\mathcal A_c$,
  there is some $p \in \mathcal A_c$ with $C = C_p$, and this $p$ is unique.
Since $\Phi_c$ is alternating,  we have $p \in \ker(M(p))$, so 
 the curve $C_p$ always contains its defining point $p$.
 
 For $p = o_c$ we obtain the special curve $C_{o_c}$. As mentioned in Section \ref{sec2},
this  is the tricanonical embedding of the curve whose Jacobian is $\mathcal A_c$.
The identity point~$o_c$ is one of six Weierstra\ss{} points of the canonical map $C_{o_c} \to \PP^1$
which is shown in (\ref{eq:center}).

Suppose we are given generators for the ideal of the
  curve $C = C_p$, where $p $ is any point in $ \mathcal{A}_c$.
From this data, we can recover $p$ using linear algebra operations.
The computation for that recovery is as follows.
The ideal  contains four independent linear forms, and these
define the linear span $\PP^4$ of the curve in $\PP^8$. Let
$L(C) \simeq \KK^5$ denote the corresponding linear subspace of $\KK^9$.
We seek $p \in L(C)$ such that 
$$  \ker M(p) \,=\, L(C). $$
Choosing a basis $v_1,\ldots,v_5$ of $L(C)$, the equations $M(p)v_i = 0$ for $i=1,\ldots,5$ give $5\cdot 9 = 45$ linear constraints on the coordinates of the point $p \in \mathbb P^8$. Indeed, note that $M(p)$ depends linearly on $p$. By assumption, this system has a solution. If $p$ is a solution in $\mathbb P^8$, then the kernel of $M(p)$ is at least $5$-dimensional, so the rank of $M(p)$ is at most $4$. Thus $p \in \mathcal A_c$, $\mathrm{rk} \, M(p) = 4$, $\ker(M(p)) = L(C)$ and $C = C_p$.

We now describe the group law $\fancyplus$ on our surface.
 Consider two generic points $p, q \in \mathcal A_c$. 
  Their sum $p \fancyplus q$ on $\mathcal{A}_c$ is found as follows.  First, we determine the vector
$$ v_{p,q} \,\,:=\,\, M(p) \cdot q \,\, = \,\, - M(q) \cdot p \,\, \in \,\, \KK^9. $$   
The  associated hyperplane $H_{p,q} := \mathbb P(v_{p,q}^\perp)$ contains
the curves $C_p$ and $C_q$. In fact, 
\[\mathcal A_c \cap H_{p,q} \,\,=\,\, C_p \cup C_q \cup C_r\]
for a unique point $r \in \mathcal A_c$. This assertion is proved in \cite[Proposition 6.3]{benedetti2021geometry}.
Indeed, the intersection on the left is a reducible curve of degree $18 = {\rm degree}(\mathcal A_c)$.
On the right, we see that it breaks into three irreducible components, each of degree $6$.

As argued above, we find $r$ from $p$ and $q$ by means of rational arithmetic.
The point $r$ thus obtained satisfies the identity $r = \fancyminus (p \fancyplus q)$ in the group law. Namely, 
 $$ p \fancyplus q \fancyplus r \,\,= \,\,o_c . $$
 To recover $p \fancyplus q$ from its inverse $\fancyminus(p\fancyplus q)=r$, we could repeat the same intersection once more.
 Namely, we could compute the residual curve $C_{p\fancyplus q}$ in the intersection:
  \[\mathcal A_c \cap H_{o_c,r} \,\,=\,\, C_{o_c} \cup C_r \cup C_{p \fancyplus q}.\]
However, as noted in \cite[Remark 3.15]{Gruson-Sam}, the involution $p \mapsto \fancyminus p$ on $\mathcal A_c$ can here in fact be described directly by restricting the involution $\iota$ of $\PP^8$ that maps a point
$$
\begin{matrix} & \big(x_{00}:x_{01}:x_{02}:x_{10}:x_{11}:x_{12}: x_{20}:x_{21}:x_{22}\bigr) \smallskip \\
{\rm to} &\, \bigl(x_{00}:x_{02}:x_{01}:x_{20}:x_{22}:x_{21}: x_{10}:x_{12}:x_{11}\bigr).\\
\end{matrix}
$$
Since subscripts are elements of the  vector space $\FF_3^2$, this is the map that swaps the coordinates $x_a$ and $x_{-a}$. Note that this indeed fixes $o_c$.
We have thus proved:

\begin{proposition}
The construction  gives
$p \fancyplus q = \iota(r)$
on the abelian surface $\mathcal{A}_c$. It describes a rational formula for $p \fancyplus q$ in terms of the coordinates of $p$ and $q$.
\end{proposition}

\begin{example}
We fix the parameter point
         $c = (1:2:2:4) \in \mathbb P^3$. The associated surface $\mathcal A_c$ 
         in $\PP^8$ is smooth and irreducible, and comes with the distinguished point
    \[o_c := \bigl(0:-1:1:-2:-2:-4:2:4:2\bigr). \]
    This point serves as the origin of the group law on $\mathcal A_c$. Using the {\tt Macaulay2} package \texttt{RationalPoints2} \cite{RationalPoints2}, one finds the following two rational points on the surface:
    \begin{align*}
        p &\,=\, \bigl(24 : -136 : 96 : 24 : -81 : 41 : -79 : -39 : 138\bigr)\, \in\, \mathcal A_c, \\
        q &\,=\, \bigl({264 : -914 : 474 : -174 : -282 : 376 : -431 : -354 : 909}) \,\in \, \mathcal A_c.
    \end{align*}
    Using our \texttt{Macaulay2} implementation, we compute their sum $p \fancyplus q$ as follows:
    \vspace{1em}
    \begin{small}
    \begin{verbatim}
    i1 : load "GroupLaw.m2"
    i2 : R = QQ[x_(0,0)..x_(2,2)];
         c = {1, 2, 2, 4};
         p = {24, -136, 96, 24, -81, 41, -79, -39, 138};
         q = {264, -914, 474, -174, -282, 376, -431, -354, 909};
         A = surfaceIdeal(c, R);
         addPoints(c, A, p, q)    
    [...]
    
    o7 = {-11895, -5674, -15731, 6772, 15897, 12539, 8, -7664, 408}
    o7 : List
    \end{verbatim}
    \end{small}
    
    The computation is done over the field ${\tt QQ}$ of rational numbers. It works as follows: first, we determine the homogeneous ideals $I_p$ and $I_q$ that cut out $C_p$ and $C_q$. They are minimally generated by $4$ linear forms and $4$ quadrics. Next, we compute the intersection $\mathcal A_c \cap H_{p,q}$. For this we saturate the ideal generated by the linear form $v_{p,q}$ and the $9$ quadrics and $3$ cubics that cut out $\mathcal A_c$ at the irrelevant ideal. We then saturate at $I_p$ and $I_q$ and obtain again $4$ linear and $4$ quadratic relations, cutting out a genus $2$ curve. We only keep the linear relations and compute a basis of the vector space they define. We wish to find $x$ such that this basis lies in the kernel of $M(x)$. Solving the corresponding linear system, we obtain the unique solution for $x$, which gives $p \fancyplus q = \iota(x)$ by permuting coordinates.
\end{example}

\begin{remark}
    The genericity assumption on $p$ and $q$ in this construction of $p \fancyplus q$ is necessary. For example, it
    does not allow one to perform the addition $p \fancyplus p$ directly, since $\Phi_c$ is alternating and so $v_{p,p} = M(p) \cdot p = 0$. To compute $p \fancyplus p$~with our implementation, we use the following trick.
    Pick two  sufficiently generic rational points $h_1,h_2 \in \mathcal A_c$ and compute 
    $\,(p \fancyplus h_1) \fancyplus (p \fancyplus h_2) \fancyminus (h_1 \fancyplus h_2)$. This equals $p \fancyplus p$.
\end{remark}

\bigskip

\noindent\textbf{Use of AI.} This project started when we asked  LLMs if \cite[Conjecture 3.5]{Ren-Sam-Sturmfels} was true. All of them said ``no''. GPT-6.1 Astra suggested that the correct ideal is the saturation of $\mathfrak I$ at $c_0c_1c_2c_3x_{00}$.
But, it was unable to find the minimal generators of that saturation. We computed the ideal generators and developed the proof of Theorem \ref{thm:main} without the help of AI. Claude (Opus 5.5 and Fable 5.2) was used for literature review and as a coding assistant. In particular, we used it to find the set $A$ such that the saturation $P:\mathrm{Pf}(M_{A, A})^\infty$ was easiest to compute. 

\bigskip

\noindent\textbf{Acknowledgments.} This research is funded by the European Union (ERC, UNIVERSE PLUS, 101118787). Views and opinions expressed are, however, those of the authors only and do not necessarily reflect those of the European Union or the European Research Council Executive Agency. Neither the European Union nor the granting authority can be held responsible for them. 

\bigskip
\bibliographystyle{plain}
\bibliography{refs}
\bigskip
\end{document}